\documentclass[a4paper, 11pt]{amsart}

\usepackage[a4paper, margin = 3cm]{geometry}

\makeatletter
\renewcommand{\paragraph}{%
  \@startsection{paragraph}{4}{\z@}%
  {.5\linespacing\@plus.7\linespacing}%
  {-.5em}%
  {\normalfont\bfseries}%
}
\makeatother

\usepackage{amsmath,amssymb,amsfonts,amsthm,mathtools}
\usepackage{enumitem}
\usepackage{hyperref}
\usepackage{cleveref}
\usepackage{dynkin-diagrams}
\usepackage{caption,subcaption}

\usepackage[backend=biber, style=numeric, maxbibnames=99, giveninits=true,
            isbn=false, url=false, doi=true, eprint=true]{biblatex}
\DeclareMathOperator{\Spin}{Spin}
\DeclareMathOperator{\PO}{PO}
\DeclareMathOperator{\SO}{SO}
\DeclareMathOperator{\GL}{GL}
\DeclareMathOperator{\SL}{SL}
\DeclareMathOperator{\SU}{SU}
\DeclareMathOperator{\spin}{\mathfrak{spin}}
\DeclareMathOperator{\Ein}{Ein}

\DeclareMathOperator{\G}{G}
\DeclareMathOperator{\so}{\mathfrak{so}}
\DeclareMathOperator{\dd}{d}

\newcommand{\R}{\mathbb{R}}
\newcommand{\C}{\mathbb{C}}

\theoremstyle{plain}
\newtheorem{theorem}{Theorem}[section]
\newtheorem{lemma}[theorem]{Lemma}
\newtheorem{proposition}[theorem]{Proposition}

\newtheorem{maintheorem}{Theorem}

\newtheorem{mainproposition}[maintheorem]{Proposition}

\theoremstyle{definition}
\newtheorem{definition}[theorem]{Definition}
\newtheorem{conjecture}[theorem]{Conjecture}

\theoremstyle{remark}
\newtheorem{remark}[theorem]{Remark}

\title{Non-existence of compact quotients of $\mathbf{H}^{4,2}$}
\author{Kewei Li and J.\ Maxwell Riestenberg}
\date{\today}

\begin{document}

\begin{abstract}
    We answer a question of Kassel--Morita--Tholozan and confirm a special case of Kobayashi's space form conjecture: the pseudo-Riemannian hyperbolic space $\mathbf{H}^{4,2}$ does not admit a compact quotient. 
    Equivalently, due to the Sharpness Theorem of Kassel and Tholozan, any $\alpha_3$-Anosov subgroup of $\mathrm{PO}(4,3)$ has virtual cohomological dimension at most $3$, where $\alpha_3$ is the short simple root of $\mathfrak{so}(4, 3)$. 
    By work of Seppi, Smith and Toulisse, this reduces to the fact that 
    no spacelike $4$-submanifold of a nearly parallel $\mathrm{G}_2'$-manifold admits a proper cocompact action by automorphisms.
\end{abstract}

\maketitle

\section{Introduction}

The \textit{pseudo-Riemannian hyperbolic space} $\mathbf{H}^{p, q}$ is the reductive homogeneous space
    \[\mathbf{H}^{p, q} = \operatorname{PO}(p, q+1)/ \operatorname{P}\left(\operatorname{O}(p, q) \times \operatorname{O}(1) \right) .\]
A \textit{Clifford--Klein form} of $\mathbf{H}^{p, q}$ is a quotient $\Gamma \backslash \mathbf{H}^{p, q}$ where $\Gamma < \operatorname{PO}(p, q+1)$ is a subgroup acting properly discontinuously on $\mathbf{H}^{p, q}$. 
When $\Gamma$ moreover acts cocompactly we say $\Gamma \backslash \mathbf{H}^{p, q}$ is a compact Clifford--Klein form (or briefly, a \textit{compact quotient}). 
The existence of compact quotients of $\mathbf{H}^{p, q}$ is a longstanding question.
In this paper we prove:
\begin{maintheorem}\label{thm: no compact quotients}
    The pseudo-Riemannian hyperbolic space $\mathbf{H}^{4, 2}$ does not admit any compact quotient.
\end{maintheorem}

Our result is compatible with Kobayashi's \textit{space form conjecture} \cite{Kob97}:
    \begin{conjecture}[Kobayashi]
        Let $p,q \ge 1$. $\mathbf{H}^{p, q}$ admits a compact quotient if and only if $(p, q) = (2k, 1)$, $(4k, 3)$ or $(8, 7)$ for some positive integer $k$.
    \end{conjecture}   
    This conjecture has been established when $1\leq p \leq q$ or $p$ is odd in \cite{CM, Wolf, Kulkarni, Kobayashi1989properactionreductive, Benoist96, Tholozan, Morita17} (we refer to \cite{KasselMoritaTholozan2026compactquotients} for a detailed discussion on the history). 
    More recently, Kassel, Morita and Tholozan made significant progress in their paper \cite{KasselMoritaTholozan2026compactquotients}: if $\mathbf{H}^{p, q}$ admits a compact quotient, then $p$ is divisible by $2^{\nu(q)}$ where $\nu(q)$ is $\lfloor q/2 \rfloor$ or $\lfloor q/2 \rfloor +1$ depending on $q$ mod $8$. 
    They consider a second conjecture, also attributed to Kobayashi and Yoshino, which, when combined with results of \cite{KasselMoritaTholozan2026compactquotients}, predicts that $\mathbf{H}^{p, q}$ admits a compact quotient if $2^{\nu(q)} \mid p$. 
    As noted by Kassel, Morita and Tholozan, this second conjecture is incompatible with Kobayashi's space form conjecture, prompting them to ask about the case of $\mathbf{H}^{4, 2}$, see \cite[Question 1.15]{KasselMoritaTholozan2026compactquotients}, the smallest case where the two conjectures make different predictions.
    Our Theorem~\ref{thm: no compact quotients} resolves their question, and hence disproves this second conjecture. 
    
\medskip
     
Our result builds on a strong connection between compact quotients and \emph{Anosov subgroups} established by Kassel and Tholozan in their Sharpness Theorem \cite{KasselTholozan2026sharpness}.
Anosov subgroups of higher rank Lie groups were introduced by Labourie \cite{Lab} for fundamental groups of negatively curved manifolds and then for general Gromov hyperbolic groups by Guichard and Wienhard \cite{GW}. 
Since then, many equivalent characterizations of Anosov subgroups have been obtained, see \cite{GGKW,KLP,BochiPotrieSambarino2019dominated,KP}, painting the picture that Anosov subgroups generalize convex cocompact subgroups of rank $1$ symmetric spaces to higher rank. 
For us, the key property of Anosov subgroups is that they admit a copy of their Gromov boundary in a partial flag manifold associated to $G$.

Let $\alpha_3$ denote the unique short simple root of the $B_3$ root system. By \cite[Coro.~1.9]{GGKW} and \cite[Th.~1.11]{KasselTholozan2026sharpness}, Theorem~\ref{thm: no compact quotients} is equivalent to Theorem~\ref{thm: 3-anosov has vcd at most 3}.

\begin{maintheorem}\label{thm: 3-anosov has vcd at most 3}
    Every $\alpha_3$-Anosov subgroup of $\PO(4,3)$ has virtual cohomological dimension at most $3$.
\end{maintheorem}

Theorem \ref{thm: 3-anosov has vcd at most 3} gives a new obstruction for Anosov subgroups and extends a result of the first author \cite{Li}.

\medskip

The key idea of this paper is that, under a suitable spin representation, an $\alpha_3$-Anosov representation in $\PO(4, 3)$ produces a projective Anosov subgroup $\Gamma$ of $\PO(4,4)$.
When such a group has connected boundary it can be seen as $\mathbf{H}^{4,3}$-convex cocompact in the sense of Danciger, Gu\'{e}ritaud and Kassel \cite{DancigerGueritaudKassel2018pseudohyperbolic}. The virtual cohomological dimension of $\Gamma$ (denoted by $\operatorname{vcd}(\Gamma)$) is at most $4$, and if it is $4$, its boundary is a topological $3$-sphere.
Then a theorem of Seppi, Smith, and Toulisse applies, producing a complete maximal spacelike $4$-manifold $M$ in $\mathbf{H}^{4,3}$ on which the group $\Gamma$ acts properly discontinuously and cocompactly \cite{SeppiSmithToulisse2023maximal}. 
On the other hand, under the spin representation $\Gamma$ preserves a so-called nearly parallel $\operatorname{G}_2'$-structure on $\mathbf{H}^{4, 3}$. 
Roughly speaking, it is a $3$-form $\varphi$ satisfying $\dd \varphi = \lambda *\varphi$ for some constant $\lambda \neq 0$. 
The $4$-form $*\varphi$ restricts to a volume form on $M$ and both $\varphi$ and $*\varphi$ descend to the compact quotient, which yields a contradiction from Stokes' theorem. 

\medskip

The preceding argument can be extended to a slightly more general class of pseudo-Riemmannian spaces with special holonomy.
Historically Berger classified the possible irreducible holonomy groups of Riemannian or pseudo-Riemannian metrics in \cite{Berger}. 
Subsequently, Bryant established the local existence of Riemannian metrics with exceptional holonomy $\operatorname{G}_2$ and $\operatorname{Spin}(7)$ in \cite{Bryant}.
Nearly parallel $\operatorname{G}_2$-structures were systematically investigated by Friedrich, Kath, Moroianu and Semmelmann \cite{FKMS}. 
Later, Kath developed the pseudo-Riemannian analogue, introducing and studying nearly parallel $\operatorname{G}_2'$-structures \cite{Kath}. 
In this setting, we establish the following theorem.

\begin{maintheorem}\label{thm: g2}
     Let $\mathbf{X}$ be a nearly parallel $\operatorname{G}_2'$-manifold and $\mathbf{G}$ be the automorphism group of $\mathbf{X}$ which preserves the $\operatorname{G}_2'$-structure. There is no pair $(M, \Gamma)$ where $M$ is a connected spacelike $4$-submanifold of $\mathbf{X}$ and $\Gamma < \mathbf{G}$ is a subgroup acting properly discontinuously and cocompactly on $M$.
\end{maintheorem}

The same strategy applies to another space form: the transitive action of $\operatorname{G}_2'$ on $\mathbf{H}^{3, 3}_+$, the non-trivial double cover of $\mathbf{H}^{3, 3}$, preserves a non-degenerate $2$-form $\omega$ satisfying $\dd \omega = \varphi_0$ the standard negative $3$-form on $\mathbb{R}^{3, 4}$. 
Consequently, we obtain the following proposition extending a result of the first author \cite{Li}. 

\begin{mainproposition} \label{prop:g2}
    Let $\Gamma < \G_2' < \PO(3,4)$ be $\mathbf{H}^{3, 3}$-convex cocompact in the sense of Danciger, Gu\'{e}ritaud and Kassel \cite{DancigerGueritaudKassel2018pseudohyperbolic}. 
    Then the virtual cohomological dimension of $\Gamma$ is at most $2$.
\end{mainproposition}

\paragraph{Outline of the paper.} 

In \Cref{sec: G2 and spin} we recall standard facts about $\G_2'$ and $\Spin(4,3)$ and prove Theorem \ref{thm: g2}. 
In \Cref{section: Anosov} we recall background on Anosov representations and prove Theorem \ref{thm: 3-anosov has vcd at most 3}.

\paragraph{Acknowledgments.} 
The first author is profoundly grateful to their advisor, Jérémy Toulisse, for his support and contributions to this project, particularly for providing a key observation. 
The authors also want to thank Fanny Kassel, Yosuke Morita and Nicolas Tholozan for their interest in this project. 
We are especially grateful to Yosuke Morita for pointing out an error in a previous draft of this paper.
The first author benefited from the workshop held in Hohenwart (August 2026) and a visit to the Max Planck Institute for Mathematics in the Sciences in Leipzig (October 2026). 
The first author acknowledges the support of the Institut Universitaire de France through the fellowship of Jérémy Toulisse.

\paragraph{AI usage statement.}
While the main strategy of the paper is our own, one key insight was provided by LLMs, which is Lemma~\ref{positive}, which is actually a classical fact essentially due to Mealy \cite{Mealy1991volume}. 
In addition the first author utilized OpenAI’s ChatGPT for clarifying background concepts, exploratory proof assistance, and language polishing.
The second author used Claude to proofread a final version.

\section{\texorpdfstring{$\G_2'$}{G2'}-structure and spin representation}\label{sec: G2 and spin}

In this section we recall the real split group $\G_2'$ and the spin representation $\Spin_0(4,3) < \SO_0(4,4)$. 

\subsection{Linear algebra of \texorpdfstring{$\G_2'$}{G2'}} \label{g2}

\paragraph{Negative $3$-form.} Let $V$ be a $7$-dimensional real vector space and $\alpha$ be a $3$-form on $V$. Hitchin defined in  \cite{Hitchin} a bilinear map $B_\alpha: V \times V \rightarrow \bigwedge^7 V^*$ by
        \[B_{\alpha} (u, v) = \frac{1}{6} (i_u \alpha) \wedge (i_v \alpha) \wedge \alpha \ .\]
It is symmetric on $V$ so it defines a linear map $K_{\alpha}: V \rightarrow V^* \otimes \bigwedge^7 V^*$ and then $\det K_\alpha \in (\bigwedge^7 V^*)^9$. 
If $\det K_{\alpha} \neq 0$, take the unique real ninth root $(\det K_{\alpha})^{\frac{1}{9}}$ as the volume form which defines an orientation on $V$ and a bilinear form $\operatorname{b}_{\alpha}$ by 
        \[\operatorname{b}_{\alpha}(u, v) = -B_{\alpha}(u, v) (\det K_{\alpha})^{-\frac{1}{9}}\ .\]
Define the cross product $\times_{\alpha}: V \times V \rightarrow V$ such that
    \[\alpha(X, Y, Z) = -\operatorname{b}_{\alpha}(X\times_{\alpha} Y, Z) \ .\]

When $\operatorname{b}_{\alpha}$ is definite, we say $\alpha$ is a \textit{positive $3$-form}. 
When $\operatorname{b}_{\alpha}$ is non-degenerate but indefinite, we say $\alpha$ is a \textit{negative $3$-form} and in this case the bilinear form has signature $(4,3)$.
These are the only two open orbits of $\operatorname{GL}(V)$ on the space of $3$-forms.
The stabilizer of a positive $3$-form is isomorphic to real compact $\operatorname{G}_2$ and the stabilizer of a negative $3$-form is isomorphic to real split $\operatorname{G}_2'$ (see, for instance, \cite{Bryant, Hitchin}).

For $V = \R^7$ consider the $3$-form 
    \begin{equation} \label{phi}
        \varphi_0 :=  e^{123} + e^{145} + e^{167} + e^{246} - e^{257} + e^{347} + e^{356} \ ,
    \end{equation}
where we use $e^{i_1 i_2 \ldots i_k}$ to denote $e^{i_1} \wedge e^{i_2} \wedge \cdots \wedge e^{i_k}$ for simplicity.
The $3$-form $\varphi_0$ is negative and we call it the \textit{standard} negative $3$-form on $\R^7$.
We define the Lie group $\operatorname{G}_2'$ as the stabilizer of $\varphi_0$.  
We use $\times$ and $\operatorname{b}$ to denote $\times_{\varphi_0}$ and $\operatorname{b}_{\varphi_0}$.

\begin{remark}
    This standard negative $3$-form $\varphi_0$ is the classic $3$-form for the imaginary part of split octonion algebra by choosing an orthonormal basis as in \cite[Sec.~5.1]{Baraglia}. For the sake of completeness, we will prove that a negative $3$-form recovers the structure of split octonion algebra.  We prove the result for the standard negative $3$-form $\varphi_0$, from which it follows for any negative $3$-form. For octonion algebra we refer to \cite{Bryant1982, Baraglia, BH}. 
\end{remark}

    Define an $8$-dimensional vector space $V_+ = \mathbb{R} e_0 \oplus V$ and extend the bilinear form $\operatorname{b}$ on $V$ to a bilinear form $\operatorname{b}_+$ on $V_+$ orthogonally by defining $\operatorname{b}_+(e_0, e_0) = -1$. Define a bilinear multiplication $\cdot: V_+ \times V_+ \rightarrow V_+$ as follows, for any $u, v\in V$ and $a, b \in \mathbb{R}$,
      \[(ae_0 + u) \cdot (be_0 + v) = \left(ab + \operatorname{b}(u, v) \right)e_0 + (av + bu + u \times v) \ .\]

\begin{proposition} \label{cross}
    $(V_+, \cdot)$ is isomorphic to the split octonion algebra. 
    In particular, we have $\operatorname{b}_+(x\cdot y, x\cdot y) = - \operatorname{b}_+(x, x) \cdot \operatorname{b}_+(y, y)$.
\end{proposition}

Although this is quite classical (see \cite{BH}), we give the proof for the sake of completeness.

\begin{proof}
    By definition of the cross product, we have $u \times v = - v \times u$ and $\operatorname{b}(u, u \times v) = 0$. Define the associator $[\ , \ , \ ]: V_+ \times V_+ \times V_+ \rightarrow V_+$ by $[x, y, z] = (x\cdot y) \cdot z - x\cdot (y \cdot z)$. 
    
    First we show that $[x, x, y] = [x, y, y] = 0$ for any $x, y \in V_+$. Consequently, the associator is alternative. It suffices to prove that, $u\cdot (u \cdot v) = (u \cdot u) \cdot v$ for any $u, v \in V$. Assume that $u$ is non-lightlike (i.e. $\operatorname{b}(u, u) \neq 0$) and then decompose $v = a u + v'$ where $a = \frac{\operatorname{b}(u, v)}{\operatorname{b}(u, u)} \in \mathbb{R}$ and $\operatorname{b}(u, v') = 0$.
    \[u \cdot (u \cdot v) =u \cdot (\operatorname{b}\left(u, v) e_0 + u \times v'\right) =  \operatorname{b}(u, v) u + u \times (u \times v') \ .\]
    Since $u$ is perpendicular to $v'$, it holds that $u \times (u \times v') = \operatorname{b}(u, u) v'$. To see this, note that by linearity, it suffices to prove
    \[e_i \times (e_i \times e_j) = \operatorname{b}(e_i, e_i) e_j\ , \quad  e_s \times (e_t \times e_j) + e_t\times (e_s \times e_j) = 0\ ,\]
    for any $i\neq j$ and $s, t, j$ pairwise distinct. 
    One can check this from the expression of $\varphi_0$.
    Note that $[u, u, v] = 0$ is a closed condition and it holds for any $v \in V$ and non-lightlike $u \in V$. Since the set $\{u\in V: \operatorname{b}(u, u) \neq 0 \}$ is dense in $V$, it follows that $[u, u, v] = 0$ for any $u, v \in V$.

    Next we show that $[u, v, u \cdot v] =0$ for any $u, v \in V$:
    \[[u, v, u \cdot v] = - [u, u \cdot v, v] = -  \left( u \cdot (u \cdot v) \right) \cdot v + u \cdot \left( (u \cdot v) \cdot v\right) = -(\operatorname{b}(u, u) v)\cdot v + u \cdot (\operatorname{b}(v, v) u) = 0\ .\]
    Thus, $0 = [u, v, u \cdot v]  = (u \cdot v) \cdot (u \cdot v) - u \cdot \left( v \cdot (u \cdot v) \right)$.  \begin{align*}
        v\cdot (u \cdot v) 
            &= v \cdot (\operatorname{b}(u, v) e_0 + u \times v)\\
            &=\operatorname{b}(u, v) v - (u \times v) \cdot v\\
            &=\operatorname{b}(u, v) v - \left(u \cdot v - \operatorname{b}(u, v) e_0\right) \cdot v\\
            &=   2 \operatorname{b}(u, v) v - \operatorname{b}(v, v) u \ .
        \end{align*}
Then
    \[u \cdot \left( v \cdot (u \cdot v) \right) = 2\operatorname{b}(u, v) \operatorname{b}(u, v)e_0 + 2 \operatorname{b}(u, v) u \times v - \operatorname{b}(u, u) \operatorname{b}(v, v)e_0\ .\]
On the other hand, $u \cdot v =  \operatorname{b}(u, v) e_0 + u \times v$ and hence
    \[(u\cdot v) \cdot (u \cdot v) = \operatorname{b}(u, v) \operatorname{b}(u, v) e_0 + 2 \operatorname{b}(u, v) u \times v+ \operatorname{b}(u\times v, u \times v) e_0\ .\]
By comparing the coefficients of $e_0$ and the part in $V$, we conclude that
    \[\operatorname{b}(u\times v, u\times v) = -\operatorname{b}(u, u) \operatorname{b}(v, v) + \operatorname{b}(u, v) \operatorname{b}(u, v) \ .\]

    It follows directly that, for any $x, y \in V_+$, we have
    \[\operatorname{b}_+(x\cdot y, x\cdot y) = - \operatorname{b}_+(x, x) \cdot \operatorname{b}_+(y, y)\ .\]
    This implies that $(V_+, \cdot)$ is a unital composition algebra up to a sign. 
    By Hurwitz's classification theorem and signature comparison, $(V_+, \cdot)$ is isomorphic to the split octonion algebra.
 \end{proof}

\paragraph{Hodge star operator and the crucial lemma.}
    We recall briefly the Hodge star operator $*_{\alpha}$ on $(V, \operatorname{b}_{\alpha}) \cong \mathbb{R}^{4, 3}$ where $\alpha$ is a negative $3$-form. 
    Assume that $\{e_1, \ldots, e_7\}$ is an ordered orthonormal basis of $(V, \operatorname{b}_{\alpha})$ with orientation form $\operatorname{vol}_{\alpha} = e^{1234567}$ where $\operatorname{b}_{\alpha}(e_s, e_s) = -1$ and $\operatorname{b}_{\alpha}(e_t, e_t) = 1$ for $s = 1, 2, 3$ and $t = 4, 5, 6, 7$. 

    For $1\leq k \leq 7$, the space of $k$-forms $\bigwedge^k(V^*)$ is spanned by $e^{i_1\cdots i_k}$ for $1\leq i_1 < \cdots < i_k \leq 7$. 
    Extend the bilinear form to $\bigwedge^k(V^*)$ by 
    \[\operatorname{b}_{\alpha} (e^{i_1\cdots i_k}, e^{j_1\cdots j_k}) = \operatorname{b}_{\alpha} (e^{i_1}, e^{j_1}) \cdots \operatorname{b}_{\alpha}(e^{i_k}, e^{j_k})\ ,\]
    for any $1\leq i_1 < \cdots < i_k \leq 7$ and $1\leq j_1 < \cdots < j_k \leq 7$. It is clear that $\operatorname{b}_{\alpha} (e^{i_1\cdots i_k}, e^{j_1\cdots j_k}) \neq 0$ if and only if $(i_1, \ldots, i_k) = (j_1, \ldots, j_k)$.

    Define the Hodge star operator $*_\alpha: \bigwedge^k(V^*) \rightarrow \bigwedge^{7-k} (V^*)$ by $\beta \wedge (*_{\alpha} \gamma) = \operatorname{b}_{\alpha} (\beta, \gamma) \operatorname{vol}_{\alpha}$. One can check that, in our case, $*_{\alpha} \circ *_{\alpha} = -\operatorname{id}: \bigwedge^k(V^*) \rightarrow \bigwedge^k(V^*)$ for any $1\leq k \leq 7$. If $V = P \oplus Q$ is an orthogonal decomposition and $\gamma$ does not vanish on $P$, then $*_{\alpha} \gamma$ does not vanish on $Q$.

The next lemma is key to the later sections. 
It is essentially due to Mealy \cite{Mealy1991volume}.

\begin{lemma} \label{positive}
    Let $\alpha$ be any negative $3$-form, then $\alpha$ does not vanish on any timelike $3$-plane $P$ in $(V, \operatorname{b}_{\alpha})$.
    Equivalently, the $4$-form $*_{\alpha} \alpha$ does not vanish on any spacelike $4$-plane $Q$ in $(V, \operatorname{b}_{\alpha})$.
\end{lemma} 

    \begin{proof}
      Let $(u_1, u_2, u_3)$ be an orthonormal basis of $P$. Recall that $\alpha (u_1, u_2, u_3) = -\operatorname{b}_{\alpha}(u_1 \times_{\alpha} u_2, u_3)$,    and $u_1 \times_{\alpha} u_2$ is perpendicular to both $u_1$ and $u_2$ by definition, we assume that $u_1 \times_{\alpha} u_2 = a u_3 + v$ where $a = \alpha(u_1, u_2, u_3) \in \mathbb{R}$ and $v$ is in the orthogonal complement of $P$. Note that $\operatorname{b}_{\alpha}(v, v) \geq 0$ with equality holds if and only if $v = 0$. 
   
    By Proposition~\ref{cross} we have $\operatorname{b}_{\alpha}(u_1 \times_{\alpha} u_2, u_1 \times_{\alpha} u_2) = -\operatorname{b}_{\alpha}(u_1, u_1) \cdot \operatorname{b}_{\alpha}(u_2, u_2) = -1$, hence 
    \[-1 = \operatorname{b}_{\alpha}(u_1 \times_{\alpha} u_2, u_1 \times_{\alpha} u_2) = a^2 \operatorname{b}_{\alpha}(u_3, u_3) + \operatorname{b}_{\alpha}(v, v) \geq -a^2\ .\]
    \end{proof}

\subsection{The split Cayley \texorpdfstring{$4$}{4}-form \texorpdfstring{$\Phi_0$}{Phi0}} \label{Cayley}

    Let $V$ be a $7$-dimensional real vector space and $\alpha$ be a negative $3$-form on $V$. By adding one extra dimension, we define $V_+ \coloneqq \mathbb{R} e_0 \oplus V$ an $8$-dimensional real vector space. 
    On $V_+$ we introduce a \textit{split Cayley $4$-form} $\Phi \coloneqq e^0 \wedge \alpha - *\alpha$ where $*$ is the Hodge star operator on $V$ with respect to the orientation and bilinear form defined by $\alpha$. 
    For the standard negative $3$-form $\varphi_0$ on $V = \R^7$ defined in (\ref{phi}) we define the \emph{standard} Cayley  $4$-form $\Phi_0$ on $V_+ = \R^8$ by
    \begin{equation}\label{eqn: def of Phi0}
        \Phi_0 \coloneqq e^0 \wedge \varphi_0 - * \varphi_0\ ,
    \end{equation}
The explicit formula of $\Phi_0$ is 
    \begin{align*}
        \Phi_0 = \, & e^{0123} + e^{0145} + e^{0167} + e^{0246} - e^{0257} + e^{0347} + e^{0356} \\
	 & \ +  e^{4567} + e^{2367} + e^{2345} + e^{1357} - e^{1346} + e^{1256} + e^{1247}\ .
    \end{align*}
Recall that the negative $3$-form endows $V$ with a bilinear form $\operatorname{b}$ of signature $(4, 3)$.
We extend it to a bilinear form $\operatorname{b}_+$ on $V_+$ orthogonally and set $\operatorname{b}_+(e_0, e_0) = -1$. 
Hence $\{e_0,e_1,\dots,e_7\}$ is orthonormal with $e_0,e_1,e_2,e_3$ timelike and $e_4,e_5,e_6,e_7$ spacelike, and $\operatorname{b}_+$ has signature $(4, 4)$. 
The following theorem is part of \cite[Th.~5]{Bryant}.

\begin{theorem}[Bryant]\label{thm: spin group as stabilizer}
    The stabilizer of $\Phi_0$ in $\GL(8,\R)$ is isomorphic to $\Spin(4,3)$ and preserves the volume form $\Phi_0 \wedge \Phi_0$. 
    Its identity component $\Spin_0(4,3)$ preserves the bilinear form $\operatorname{b}_+$. 
    In particular, we get an embedding $\Spin_0(4,3) < \SO_0(4,4)$.
    The action of $\Spin_0(4,3)$ on the space $\mathbf{H}^{4, 3}_+$ of unit timelike vectors in $\mathbb{R}^{4, 4}$ is transitive with point stabilizers isomorphic to $\operatorname{G_2}'$.
\end{theorem}

Bryant proves the analogous statement for $\Spin(7) < \SO(8)$. 
For the sake of completeness, we prove this theorem following his method with minor modifications.

\begin{proof}
    Let $G$ denote the stabilizer of $\Phi_0$ in $\GL(8,\R)$.
    We will show that $G$ is isomorphic to $\Spin(4,3)$, i.e.\ a non-trivial linear double cover of $\SO(4,3)$. 
    We begin by noting that $\Phi_0 \wedge \Phi_0$ is nonzero, so $G < \SL(8,\R)$. 

    Following \cite{Bryant}, there is another description of $\Phi_0$: we have $\Phi_0 = \frac{1}{2} \alpha^2 + \operatorname{Re} \beta$ where
    \begin{align*}
        \alpha &:= e^{01} + e^{23} + e^{45} + e^{67} \ ;\\
        \beta &:= (e^0 + i e^1) \wedge (e^2 + i e^3) \wedge (e^4 - ie^5) \wedge (e^6 - i e^7) \ .
    \end{align*}
    Define 
        \[z_1 :=  e^0 + i e^1\ , \quad z_2 := e^2 + i e^3\ ,\quad  z_3 := e^4 - ie^5 \ ,\quad  z_4:= e^6 - i e^7 \ ,\]
    then
    \begin{align*}
        \alpha &= \frac{i}{2} \left(z_1 \wedge \overline{z}_1 + z_2 \wedge \overline{z}_2 - z_3 \wedge \overline{z}_3 -z_4 \wedge \overline{z}_4 \right) \ ;\\
        \beta &= z_1 \wedge z_2 \wedge z_3 \wedge z_4 \ .
    \end{align*}
    We set $H < G$ to be the subgroup stabilizing $\alpha$ and $\beta$. 
    Then $H$ also preserves the complex structure $J$ compatible with the coordinates $z_1,z_2,z_3,z_4$. 
    Since $\alpha(v,w) = \operatorname{b}_+(v, Jw)$ and $\beta$ is the holomorphic volume form, $H = \SU(2,2)$. 
    The action of $H$ on 
    \[ \mathbf{H}^{4,3}_+ = \{ v \in \R^{4,4} : \operatorname{b}_+(v, v) = -1 \} \]
    is transitive. 
    To see this, note that the action of $\SU(2,2)$ on the space of timelike complex lines in $\C^{2,2}$ is transitive, and that the stabilizer of a timelike complex line in $\SU(2,2)$ is $\operatorname{S}(\operatorname{U}(1) \times \operatorname{U}(2, 1))$, where $\operatorname{U}(1)$ acts transitively on the  set of unit timelike real vectors with the same complex span. 

    Now let $H'$ be the stabilizer in $G$ of the timelike ray $\R_+ e_0$ in $\R^{4,4}$.
    For $h \in H'$ we have $h(e_0) = \lambda e_0$ for some $\lambda>0$ such that $h^\ast(e^0) = \lambda e^0 + \gamma$ where $\gamma(e_0)=0$. 
    In particular $h^\ast(\varphi_0) \in \bigwedge^3 V^\ast $ and $h^\ast(\ast \varphi_0) \in \bigwedge^4 V^\ast$.    
    Applying $h^\ast$ to \Cref{eqn: def of Phi0} we have
        \[ e^0 \wedge \varphi_0 - * \varphi_0 =  \lambda e^0 \wedge h^\ast(\varphi_0) + \gamma \wedge h^\ast(\varphi_0) - h^\ast(* \varphi_0) .\]
     We compute
        \[ h^\ast(\varphi_0) = \lambda^{-1} \varphi_0, \text{ and } h^\ast(\ast \varphi_0) = \ast \varphi_0 +\gamma \wedge h^\ast(\varphi_0) = \ast \varphi_0 + \lambda^{-1} \gamma \wedge \varphi_0 \ .\]
    In the induced map $\bar{h}$ on $\mathbb{R}^{4, 4} / \R e_0$, we find that $\bar{h} = \lambda^{-1/3} a$ where $a \in \G_2'$. 
    Then 
        \[ \lambda^{-4/3} \ast \varphi_0 = \ast \varphi_0 + \lambda^{-1} \gamma \wedge \varphi_0 \]
    and by wedging both sides with $\varphi_0$ we may conclude that $\lambda = \pm 1$ and $\gamma \wedge \varphi_0=0$. 
    Since $\lambda >0$ by assumption, $\lambda =1$. Consider the space $\{\eta \in V^*: \eta \wedge \varphi_0 = 0\}$ and note that this space is $\operatorname{G}_2'$-invariant. Since the action of $\operatorname{G}_2'$ on $V^*$ is irreducible, this space is either trivial or $V^*$. Obviously there exists $\eta \in V^*$ such that $\eta\wedge \varphi_0 \neq 0$, then this space is trivial. Therefore $\gamma = 0$ and $h^* (e^0) = e^0$. It follows that $H' = \G_2'$. Moreover, the orbit of $e_0$ under $G$ only intersects $\R_+ e_0$ in $\{e_0\}$.

    Now we claim that the identity component $G_0$ preserves the bilinear form $\operatorname{b}_+$. 
    Otherwise, there is a path $g_t$ in $G$ with $g_0$ the identity element and $\operatorname{b}_+ (g_1 e_0, g_1 e_0) \ne -1$. 
    Up to replacing $g_t$ with a shorter path we may assume that $\operatorname{b}_+( g_1 e_0, g_1 e_0) < 0$ and not equal to $-1$.
    Then there exists $ h \in H$ so that $ h g_1 e_0 \in \R_+ e_0$. 
    Since $H$ preserves $\operatorname{b}_+$, this contradicts the previous paragraph.
    As a consequence, we obtain a fibration $\G_2' \to G_0 \to \mathbf{H}^{4,3}_+$, so that $G$ has dimension $21$.
    
    Our next goal is to verify that $G$ has a simple Lie algebra. 
    Since $G$ is the stabilizer of $\Phi_0$ in $\GL(8, \mathbb{R})$, its Lie algebra is
          \[ \mathfrak{g} = \operatorname{Lie}(G) = \left\{ X \in \mathfrak{gl}(8,\R) : T_X \Phi_0 =0 \right\} \ ,\]  
    where 
        \[T_X e^{s_1 s_2 s_3 s_4} = (Xe^{s_1}) \wedge e^{s_2s_3s_4} + e^{s_1} \wedge (X e^{s_2}) \wedge e^{s_3s_4} + e^{s_1s_2}\wedge (Xe^{s_3}) \wedge e^{s_4}+ e^{s_1s_2s_3} \wedge (Xe^{s_4})\ .\]
    Note that this Lie algebra $\mathfrak{g}$ is $\theta$-stable, where $\theta(X)=-X^T$. 
    This follows from the fact that $\ast_0 T_X \ast_0 = - T_{X^T}$ on $\bigwedge^4\left( (\mathbb{R}^8)^*\right)$ for traceless $X$ and $\ast_0 \Phi = \Phi$, where $\ast_0$ denotes the Hodge star operator for the standard (positive definite) inner product. 
    This shows that $\mathfrak{g}$ is reductive.

    Next we consider the classification of reductive Lie algebras.
    Examine the complex simple Lie algebras of dimension at most $21$ which contain the complex $\mathfrak{g}_2^\mathbb{C}$: these are only $\so(7,\C)$ and $\mathfrak{g}_2^\mathbb{C}$ itself (for example, $\mathfrak{sp}(6,\C)$ cannot occur because $\mathfrak{g}_2^\mathbb{C}$ has no non-trivial $6$-dimensional representation).
    Then $\mathfrak{g}$ must be either $\so(4,3)$ or $\mathfrak{g}_2' \oplus \mathfrak{g}'$ where $ \mathfrak{g}'$ is reductive.  
    The second case is impossible, since $G$ contains the simple subgroup $\SU(2,2)$ of dimension $15$. 
      
    We have shown that $G$ has Lie algebra $\mathfrak{so}(4,3)$. 
    By examining the long exact sequence in homotopy groups associated to the fibration $\G_2' \to G_0 \to \mathbf{H}^{4,3}_+$ one also sees that $G_0$ has fundamental group $\mathbb{Z}/2$.
    Since $G$ is a linear non-trivial double cover of $\SO(4,3)$, it is $\Spin(4,3)$.
\end{proof}

\subsection{Nearly parallel \texorpdfstring{$\G_2'$}{G2'}-manifolds and proof of Theorem \ref{thm: g2}}
    
    In this section we recall the definition of nearly parallel $\operatorname{G}_2'$-manifolds, prove Theorem~\ref{thm: g2} and give two examples. We refer to \cite{Kath} for more detailed discussions.
    
    \begin{definition}
        Let $\mathbf{X}$ be a smooth manifold of dimension $7$. 
        \begin{enumerate}[label=(\roman*)]
            \item A \textit{$\operatorname{G}_2'$-structure} on $\mathbf{X}$ is a $3$-form $\varphi$ such that, for every $x\in \mathbf{X}$, the $3$-form $\varphi_x$ is negative in the sense of Section~\ref{g2}. In this case $(\mathbf{X}, \varphi)$ is called a \emph{$\operatorname{G}_2'$-manifold}.
            \item The \emph{automorphism group} of $(\mathbf{X}, \varphi)$ is defined as $\mathbf{G} \coloneqq \{f\in \operatorname{Diff}(\mathbf{X}): f^* \varphi = \varphi\}$.
            \item A $\operatorname{G}_2'$-structure is called \textit{nearly parallel} if $\dd\varphi = \lambda *\varphi$ for some constant $\lambda \in \mathbb{R}\setminus \{0\}$, where the Hodge star operator is with respect to the orientation and the bilinear form defined by the negative $3$-form $\varphi$ as in Section~\ref{g2}.
        \end{enumerate}
    \end{definition}

    \begin{proof}[Proof of Theorem~\ref{thm: g2}]
        By definition $M$ is a connected spacelike $4$-submanifold. 
        By Lemma~\ref{positive}, the $4$-form $\ast \varphi$ does not vanish on $M$. 
        Then, it is a volume form on $M$ and defines an orientation.

        Since $\Gamma$ acts properly discontinuously and cocompactly on $M$, the quotient $N \coloneqq \Gamma \backslash M$ is a compact connected orbifold. 
        The group $\Gamma$ preserves both $\varphi$ and $*\varphi$, hence it preserves the orientation of $M$ and moreover these forms descend to $N$. 
        Since $\varphi$ is nearly parallel, there is $\lambda \ne 0$ so that $\mathrm{d} \varphi = \lambda \ast \varphi$, so by Stokes' theorem for orbifolds, see \cite{Satake1957orbifolds},
            \[\int_N *\varphi = \int_{N} \tfrac{1}{\lambda} \dd \varphi = 0 \ ,\]
        a contradiction.
  \end{proof}

    \subsection{Examples: \texorpdfstring{$\mathbf{H}^{4, 3}_+$}{H 4,3+} and \texorpdfstring{$\mathbf{H}^{4, 3}$}{H 4,3}}
   
    Let $(V_+, \operatorname{b}_+)$ be the $8$-dimensional real vector space defined in Section~\ref{Cayley}.  Consider the inclusion
    \[ j \colon \mathbf{H}^{4, 3}_+ = \{v\in V_+: \operatorname{b}_+(v, v) = -1\} \hookrightarrow V_+\ .\]
    Define a $3$-form $\varphi$ and a $4$-form $\psi$ on $\mathbf{H}^{4, 3}_+$ by the contraction and pullback
        \[\varphi_x := \iota_x \Phi_0 = \iota_{\frac{\partial}{\partial r}} \Phi_0 \ , \quad \psi_x:= (j^* \Phi_0)_x \ ,\]
    for any $x \in \mathbf{H}^{4, 3}_+$, where $\frac{\partial}{\partial r}$ is the position vector of $x$. 
    By definition, both $\varphi$ and $\psi$ are $\operatorname{Spin}_0(4, 3)$-invariant.

    \begin{lemma}
        The $3$-form $\varphi$ endows $\mathbf{H}^{4, 3}_+$ with a nearly parallel $\operatorname{G}_2'$-structure with automorphism group $\mathbf{G} = \operatorname{Spin}_0(4,3)$.
    \end{lemma}
    
    \begin{proof}
        Note that $T_{e_0} \mathbf{H}^{4, 3}_+ = e_0^\perp = \mathbb{R}^{4, 3}$ and $\varphi_{e_0} = \varphi_0$ is the standard negative $3$-form defined in Section~\ref{g2}. The $\operatorname{Spin}_0(4, 3)$-invariance of $\varphi$ and $\psi$ shows that $\varphi$ endows $\mathbf{H}^{4, 3}_+$ with a $\operatorname{G}_2'$-structure and $\psi = -*\varphi$.
        
        Now we check that $\dd \varphi = 4 \psi$. 
        Consider the $\operatorname{Spin}_0(4, 3)$-invariant open set
            \[\tilde{\mathbf{H}}_+^{4, 3} \coloneqq \{w\in \mathbb{R}^{4, 4} : \operatorname{b}_+(w, w) <0\} \cong \mathbb{R}_{>0} \times \mathbf{H}^{4, 3}_+ \ ,\]
        and note that $(\Phi_0)_w =  r^3 \dd r \wedge \varphi + r^4 \psi$ where $w \in \tilde{\mathbf{H}}_+^{4, 3}$ and $r = \lvert \operatorname{b}_+(w, w) \rvert^{1/2}$. 
        Since $\Phi_0$ is closed by definition, $\psi$ is also closed on $\mathbf{H}^{4, 3}_+$, hence
        \[0 = \dd \Phi_0 = -r^3 \dd r \wedge \dd \varphi + 4 r^3 \dd r \wedge \psi \ . \]
        Applying $\iota_{\frac{\partial}{\partial r}}$ we have  $ \dd \varphi = 4 \psi$ on $\mathbf{H}^{4, 3}_+$.

        We have already observed that $\operatorname{Spin}_0(4, 3)$ is contained in the automorphism group $\mathbf{G}$.
        If $g \in \mathbf{G}$ is any automorphism, it is also a pseudo-Riemannian isometry, hence, determined by its derivative at a point.
        But the stabilizer in $\Spin_0(4,3)$ of a point already contains $\operatorname{G}_2'$, so $\mathbf{G} = \operatorname{Spin}_0(4, 3)$. 
    \end{proof}
    
    Consider the double cover $\operatorname{pr}: \mathbf{H}^{4, 3}_+ \rightarrow \mathbf{H}^{4, 3}$ by identifying $x$ and $Ax:= -x$, we claim that $A$ preserves $\varphi$. Indeed, for any $x\in \mathbf{H}^{4, 3}_+$ and $v_1, v_2, v_3 \in T_x \mathbf{H}^{4, 3}_+$,
    \begin{align*}
        \left(A^* \varphi\right)_x (v_1, v_2, v_3)
            &= \varphi_{Ax} (Av_1, Av_2, Av_3)\\
            &= \Phi_0( Ax, Av_1, Av_2, Av_3)\\
            &= \Phi_0(-x, -v_1, -v_2, -v_3)\\
            &= \varphi_x(v_1, v_2, v_3) \ .
    \end{align*}
    Then we can descend $\varphi$ to $\mathbf{H}^{4, 3}$. Note that $\operatorname{Spin}_0(4, 3)/ \{\pm I\}$ preserves the descended negative $3$-form and acts transitively on $\mathbf{H}^{4, 3}$  with point stabilizers conjugate to $\operatorname{G}_2'$, we conclude the following lemma.  

    \begin{lemma} \label{S34}
        $\mathbf{H}^{4, 3}$ is a nearly parallel $\operatorname{G}_2'$-manifold with automorphism group $\mathbf{G} \cong \PO_0(4, 3)$.
    \end{lemma}

\section{Anosov representations}\label{section: Anosov}

In this section we recall some background on Anosov representations, the pseudo-Riemannian hyperbolic space $\mathbf{H}^{p, q}$ and then we prove the main theorem.

\subsection{Anosov subgroups}\label{sec: Anosov}

We briefly consider a more general setting, see a standard reference such as \cite{Helgason1978symmetricspaces} or \cite{eberlein1996geometry} for details.
Let $G$ be a semisimple Lie group (connected with finite center).
Let $K$ be a maximal compact subgroup.
There is a Cartan decomposition of their Lie algebras 
    \( \mathfrak{g} = \mathfrak{k} \oplus \mathfrak{p} .\)
A maximal abelian subspace $\mathfrak{a}$ of $\mathfrak{p}$ is a \emph{Cartan subspace}.
The adjoint action of $\mathfrak{a}$ on $\mathfrak{g}$ decomposes $\mathfrak{g}$ into its restricted root space decomposition, indexed by $0$ and $\Lambda \subset \mathfrak{a}^\ast$, the set of restricted roots. 
A \emph{positive Weyl chamber} $\mathfrak{a}^+$ in $\mathfrak{a}$ is a component of $\mathfrak{a} \setminus \bigcup_{\alpha \in \Lambda} \ker \alpha$.
The codimension one faces of $\mathfrak{a}^+$ are the kernels of \emph{simple roots} and possibly their larger multiples.

For any $g \in G$ there exist $k,k' \in K$ and $A \in \overline{\mathfrak{a}^+}$ so that $g = k \exp(A) k'$.
Moreover, the element $A$ is uniquely determined by this property, and is defined to be the \emph{Cartan projection} $\mu(g)=A$. 
Let $\Theta$ be a subset of the simple restricted roots $\Delta$.

\begin{definition}[Anosov subgroup]
    A finitely generated subgroup $\Gamma$ of $G$ is called \emph{$\Theta$-Anosov} if there exists a constant $c>0$ so that 
        \[ \forall \alpha \in \Theta, \quad \alpha(\mu(\gamma)) \ge c \lvert \gamma \rvert - c \]
    where $\lvert \gamma \rvert$ denotes the word length.
\end{definition}

The fact that this definition is equivalent to the earlier definitions was proved by Kapovich--Leeb--Porti \cite{KapovichLeebPorti2018Morselemma}, and then reproved by Bochi--Potrie--Sambarino \cite{BochiPotrieSambarino2019dominated} by another method.
In particular, they establish that Anosov subgroups are Gromov hyperbolic.

\begin{remark}
    When $G$ has finitely many connected components, a finitely generated subgroup $\Gamma$ has a finite index subgroup $\Gamma_0 = G_0 \cap \Gamma$, where $G_0$ is the identity component. 
    In this case we say that $\Gamma$ is $\Theta$-Anosov when $\Gamma_0$ is $\Theta$-Anosov.
\end{remark}

\subsection{Cartan subspaces and simple roots for \texorpdfstring{$\spin(4,3)<\so(4,4)$}{spin(4,3)<so(4,4)}}

We describe the Cartan subspaces for the Lie algebras of interest to us: $\spin(4,3)<\so(4,4)$ associated to the spin representation $\Spin_0(4,3) < \SO_0(4,4)$ from the previous section (here we write $\spin(4,3)$ just to emphasize the spin representation, as opposed to the ``standard'' inclusion of $\so(4,3)$ into $\so(4,4)$, which preserves a timelike vector). 

Let $E^i_j$ denote the matrix with a $1$ in its $(i,j)$th entry and zeros elsewhere.
Write $\mathfrak{a} = \operatorname{Span}(X_0, X_1, X_2, X_3)$ where $X_s = E^{s}_{s+4} + E^{s+4}_s$. 
Observe that $\mathfrak{a}$ is an abelian subspace of $\so(4, 4)$ which contains a real diagonalizable element with all distinct eigenvalues, while every element of $\so(4, 4)$ diagonal in that already lies in $\mathfrak{a}$; hence it is a Cartan subspace.
A set of simple (restricted) roots is given by the functionals $\Delta = \{\beta_1, \beta_2, \beta_{4^-}, \beta_{4^+}\}$ defined by, for $X = aX_0 + b X_1 + cX_2 + d X_3$, 
    \[\beta_1(X) = a+b\ , \quad \beta_2 (X) = -b+c \ ,\quad \beta_{4^-} (X) = -c-d \ , \quad \beta_{4^+}(X) = -c+d \ .\]
    
\begin{lemma}
    Write $X = aX_0 + b X_1 + cX_2 + d X_3$. 
    Then $X \in \mathfrak{spin}(4, 3)$ if and only if $a+b+c+d = 0$.
\end{lemma}

\begin{proof}
    By definition $\Spin_0(4, 3)$ is the stabilizer of the Cayley $4$-form $\Phi_0$, hence we have
            \[\mathfrak{spin}(4, 3) = \{X \in \mathfrak{gl}(8, \mathbb{R}): T_X \Phi_0 = 0\}\ ,\]
    where 
        \[T_X e^{s_1 s_2 s_3 s_4} = (Xe^{s_1}) \wedge e^{s_2s_3s_4} + e^{s_1} \wedge (X e^{s_2}) \wedge e^{s_3s_4} + e^{s_1s_2} \wedge (Xe^{s_3}) \wedge e^{s_4}+ e^{s_1s_2s_3} \wedge (Xe^{s_4})\ .\]
    Then the claim follows from the following equations:
        \begin{align*}
        T_{X_0} \Phi_0 &= -e^{1234} - e^{1467} + e^{2457} - e^{3456} + e^{0567} + e^{0235} - e^{0136} + e^{0127}\ ; \\
        T_{X_1} \Phi_0 &= e^{0235} + e^{0567} - e^{3456} + e^{2457} + e^{0127} - e^{0136} - e^{1467} - e^{1234} \ ;\\
        T_{X_2}  \Phi_0 &= -e^{0136} + e^{0567} - e^{3456} - e^{1467} + e^{0127} + e^{0235} + e^{2457} - e^{1234}\ ;\\
        T_{X_3} \Phi_0 &= e^{0127} + e^{0567} + e^{2457} - e^{1467} - e^{0136} + e^{0235} - e^{3456} - e^{1234}\ .
        \end{align*}
\end{proof} 

We conclude that $\mathfrak{a}' \coloneqq \operatorname{Span}(H_1, H_2, H_3)$ is a Cartan subspace of $\mathfrak{spin}(4, 3)$ compatible with the inclusion morphism, where 
    \[H_1 = \frac{X_0 - X_1 - X_2 + X_3}{2}\ ,\quad H_2 = \frac{X_0 - X_1 + X_2 - X_3}{2}\ , \quad H_3= \frac{X_0 + X_1 - X_2 - X_3}{2}\ .\]
We choose our simple roots $\{\alpha_1, \alpha_2, \alpha_3\}$ defined by, for $H = t_1 H_1 + t_2 H_2 + t_3 H_3$,
    \[\alpha_1(H) = t_1 - t_2\ , \quad \alpha_2(H) = t_2 - t_3\ ,\quad \alpha_3(H) = t_3\ .\]
Consider in $\mathfrak{a}$, 
    \[H = \frac{t_1 + t_2 + t_3}{2} X_0 + \frac{-t_1 -t_2 +t_3}{2} X_1 + \frac{-t_1 + t_2 -t_3}{2} X_2 + \frac{t_1 -t_2 -t_3}{2} X_3 \ ,\]
we have $\beta_1(H) = \beta_{4^-}(H) = \alpha_3(H) = t_3$, hence, $\beta_1|_{\mathfrak{a}'} = \beta_{4^-}|_{\mathfrak{a}'} = \alpha_3$.
We deduce the following.

\begin{lemma}\label{lemma: 3-anosov into SO44}
    An $\alpha_3$-Anosov subgroup $\Gamma < \Spin_0(4,3)$ includes as a $\{\beta_1,\beta_{4^-}\}$-Anosov subgroup of $\SO_0(4,4)$.
\end{lemma}

\begin{figure}
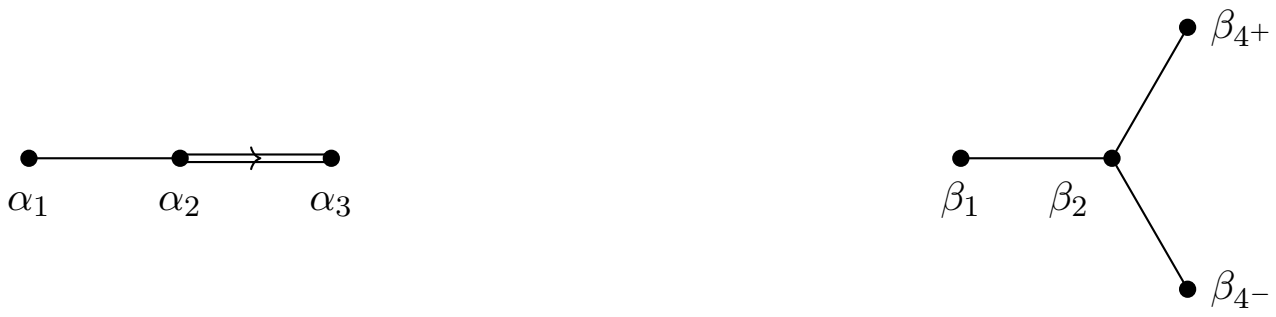

    \begin{subfigure}{0.45\textwidth}
        \centering
        \dynkin[edge length=1cm, labels={\alpha_1,\alpha_2,\alpha_3}] B{3}
        \label{fig:dynkin-b3}
    \end{subfigure}
    \hfill
    \begin{subfigure}{0.45\textwidth}
        \dynkin[edge length=1cm, labels={\beta_1,\beta_2,\beta_{4^+},\beta_{4^-}}] D{4}
        \label{fig:dynkin-d4}
    \end{subfigure}
    \caption{Dynkin diagrams for the $B_3$ root system of $\mathfrak{so}(4,3)$ (left) and the $D_4$ root system of $\mathfrak{so}(4,4)$ (right).}
    \label{fig:dynkin diagrams}
\end{figure}

\begin{remark}
    The singletons of $\Delta$ correspond to the minimal flag manifolds of $\PO(4,4)$.
    These are the Einstein universe $\Ein^{3,3}$ (corresponding to $\beta_1$), the space of photons (corresponding to $\beta_2$), and two closed orbits of isotropic $4$-planes (corresponding to $\beta_{4^+},\beta_{4^-}$), which explains our choice of notation.
\end{remark}

\subsection{Pseudo-Riemannian hyperbolic space \texorpdfstring{$\mathbf{H}^{p, q}$}{Hpq}}
    We recall briefly $\mathbf{H}^{p, q}$-convex cocompactness established in \cite{DancigerGueritaudKassel2018pseudohyperbolic} and the main theorem in \cite{SeppiSmithToulisse2023maximal}. Let $\mathbb{R}^{p, q+1}$ be a $(p+q+1)$-dimensional real vector space equipped with a bilinear form $\operatorname{b}$ of signature $(p, q+1)$. The pseudo-Riemannian hyperbolic space $\mathbf{H}^{p, q}$ is defined as
    \[\mathbf{H}^{p, q} = \mathbb{P} \{v\in \mathbb{R}^{p, q+1}: \operatorname{b}(v, v) < 0 \} \ .\]
    As mentioned in the introduction, it can be realized as a homogeneous space $\operatorname{PO}(p, q+1)/ \operatorname{P}(\operatorname{O}(p, q) \times O(1))$. 
    The bilinear form $\operatorname{b}$ induces a natural pseudo-Riemannian structure of signature $(p, q)$ on $\mathbf{H}^{p, q}$.
    
    The following (special case of a) Theorem of Kassel--Tholozan links the compact quotients of $\mathbf{H}^{p, q}$ with Anosov representations (and proves that Theorem~\ref{thm: no compact quotients} is equivalent to Theorem~\ref{thm: 3-anosov has vcd at most 3}).

    In order to state the theorem, we first recall that the cohomological dimension of a group is the largest $n$ where the cohomology $H^n(\Gamma,M)$ is non-vanishing for some $\Gamma$-module $M$ \cite{Serre}. 
    The virtual cohomological dimension of a virtually torsion-free group is the cohomological dimension of any torsion-free finite index subgroup.
    By a theorem of Bestvina and Mess \cite{BestvinaMess}, for a virtually torsion-free hyperbolic group, the virtual cohomological dimension is also the topological dimension of the Gromov boundary plus $1$. 

    \begin{theorem}[Kassel--Tholozan {\cite[Th.~1.11, Table~1]{KasselTholozan2026sharpness}}] \label{Kassel--Tholozan}
        Let $p, q$ be positive integers such that $p > q+1$ and  $\Gamma$ be a discrete subgroup of $\PO(p, q+1)$.
        The pair $(\mathbf{H}^{p, q}, \Gamma)$ defines a compact quotient if and only if $\Gamma$ is an $\alpha_{q+1}$-Anosov subgroup of $\PO(p, q+1)$ of virtual cohomological dimension $p$, where $\alpha_{q+1}$ is the unique short simple restricted root of $\so(p, q+1)$.
    \end{theorem}

    \begin{remark}
        If $\Gamma$ is an $\alpha_{q+1}$-Anosov subgroup of $\PO(p, q+1)$, the action on $\mathbf{H}^{p, q}$ is properly discontinuous by Benoist--Kobayashi criterion \cite{Benoist96, Kobayashi96} (see \cite[Coro.~1.9]{GGKW}). The dimension condition implies that the action is also cocompact by Kobayashi \cite[Coro.~5.5]{Kobayashi1989properactionreductive}.
    \end{remark}

    Although it appears somewhat implicitly in our argument, it is important that the hypothetical groups we consider are convex cocompact in the sense of Danciger, Guéritaud, and Kassel.
    
    \begin{definition}[{Danciger--Guéritaud--Kassel \cite[Def.~1.2]{DancigerGueritaudKassel2018pseudohyperbolic}}] A discrete subgroup $\Gamma$ of $\PO(p, q+1)$ is \textit{$\mathbf{H}^{p, q}$-convex cocompact} if it acts properly discontinuously and cocompactly on some properly convex closed subset $C$ of $\mathbf{H}^{p, q}$ with nonempty interior whose ideal boundary $\partial_i C \coloneqq \overline{C} \setminus C$ does not contain any nontrivial projective segment.
    \end{definition}
    
    Here a subset $C\subset \mathbf{H}^{p, q}$ is said to be properly convex if its closure is contained and convex in some affine chart. 
    The $\mathbf{H}^{p, q}$-convex cocompact subgroups are closely related to Anosov subgroups:
    \begin{theorem}[{Danciger--Guéritaud--Kassel \cite[Th.~1.24]{DancigerGueritaudKassel2024realprojective}}]
        Let $p\geq 2$ and $q \geq 1$. For an infinite discrete subgroup $\Gamma$ of $\PO(p, q+1)$, the following are equivalent:
        \begin{itemize}
            \item $\Gamma$ is $\mathbf{H}^{p, q}$-convex cocompact.
            \item $\Gamma$ is word hyperbolic, the inclusion $\Gamma \hookrightarrow \PO(p, q+1)$ is $\alpha_1$-Anosov, and the proximal limit set $\Lambda_\Gamma \subset \partial_\mathbb{P} \mathbf{H}^{p, q}$ is negative. Here $\alpha_1$ is the first simple restricted root of the Lie algebra $\so(p, q+1)$.
        \end{itemize}
    \end{theorem}
    \begin{remark}\label{dgk}
        When the Gromov boundary is connected, the limit set defined by an $\alpha_1$-Anosov representation $\rho$ is either positive or negative. When $p > q+1$ and $\operatorname{vcd}(\Gamma) = p$, the limit set is negative for dimension reasons and hence the representation $\rho$ is $\mathbf{H}^{p, q}$-convex cocompact. 
        Moreover, in such a case, the Gromov boundary is a topological $(p-1)$-sphere. 
        When $p = q+1$, we can assume the limit set is negative, up to reversing the sign of the bilinear form if necessary. See \cite{DancigerGueritaudKassel2018pseudohyperbolic} and \cite[Coro.~11.10]{DancigerGueritaudKassel2024realprojective} for more details.
    \end{remark}

    \begin{theorem}[{Seppi--Smith--Toulisse  \cite[Coro.~1.1]{SeppiSmithToulisse2023maximal}}] \label{thm:SST}
    Let $\Gamma$ be a word hyperbolic group with Gromov boundary homeomorphic to a $(p-1)$-sphere. Every $\mathbf{H}^{p, q}$-convex cocompact representation $\rho: \Gamma \rightarrow \PO(p, q+1)$ preserves a unique complete maximal spacelike $p$-submanifold $M$ in $\mathbf{H}^{p, q}$. Furthermore, $\rho$ acts properly discontinuously and cocompactly on $M$.
    \end{theorem}

\subsection{Proofs of Theorem~\ref{thm: 3-anosov has vcd at most 3} and Proposition~\ref{prop:g2}}

\begin{proof}[Proof of Theorem B] 
    By \cite[Prop.~8.3]{GW}, it suffices to prove that the virtual cohomological dimension cannot be $4$. 
    For the sake of contradiction, let us suppose the existence of an $\alpha_3$-Anosov subgroup $\Gamma_1$ of $\operatorname{PO}(4, 3)$ with $\operatorname{vcd} (\Gamma_1) = 4$, 
    By Theorem~\ref{Kassel--Tholozan}, $\Gamma_1$ acts properly discontinuously and cocompactly on $\mathbf{H}^{4, 2}$.
    By \cite[Coro.~4.9]{KasselTholozan2026sharpness}, the Gromov boundary of $\Gamma_1$ is connected.
    
    Now set $\Gamma_2 \coloneqq \Gamma_1 \cap \operatorname{PO}_0(4, 3)$ and note that $\Gamma_2$ is a subgroup of $\Gamma_1$ of finite index. 
    Identify $\operatorname{PO}_0(4, 3)$ with $\operatorname{SO}_0(4, 3)$, consider the double cover $p \colon \operatorname{Spin}_0(4, 3) \rightarrow \operatorname{SO}_0(4, 3)$, and set $\Gamma_3 \coloneqq p^{-1} (\Gamma_2)$. 
    We view $\Gamma_3$ under the spin representation (recalled in Section \ref{Cayley}) $\operatorname{Spin}_0(4, 3) < \operatorname{SO}_0(4, 4)$ as a subgroup of $\SO_0(4,4)$. 
    Denote the double cover by $p'\colon \operatorname{SO}_0(4, 4) \rightarrow \operatorname{PO}_0(4, 4)$, and set $\Gamma_4 \coloneqq p'(\Gamma_3) < p'(\operatorname{Spin}_0(4, 3)) < \operatorname{PO}_0(4, 4)$.
    The group $\Gamma_4$ is obtained from $\Gamma_1$ from a finite sequence of passing to a finite index subgroups and quotients with finite kernel. 
    So they are quasi-isometric with homeomorphic Gromov boundaries and the same virtual cohomological dimension \cite{Serre}.
    
   By \Cref{lemma: 3-anosov into SO44}, $\Gamma_4$ is a $\{\beta_1, \beta_{4^-}\}$-Anosov subgroup of $\operatorname{PO}_0(4, 4)$ with $\operatorname{vcd}(\Gamma_4) = 4$. 
   The proximal limit set $\Lambda_{\Gamma_4}$ is the image of the Anosov boundary map $\xi_{\beta_1} \colon \partial_\infty \Gamma_4 \to \partial_{\mathbb{P}} \mathbf{H}^{4, 3}$. 
   Since the Gromov boundary $\partial_\infty \Gamma_4$ is connected, the proximal limit set $\Lambda_{\Gamma_4}$ is connected. 
   It is then either positive or negative in the sense of \cite{DancigerGueritaudKassel2018pseudohyperbolic}. 
   We assume that $\Lambda_{\Gamma_4}$ is negative, up to reversing the sign of the bilinear form if necessary. By \cite[Coro.~11.10]{DancigerGueritaudKassel2024realprojective} (see Remark~\ref{dgk}), the Gromov boundary $\partial_{\infty} \Gamma_4$ is a topological $3$-sphere.

    Applying Theorem~\ref{thm:SST}, there is a complete spacelike $4$-manifold $M$ in $\mathbf{H}^{4, 3}$ such that $\Gamma_4$ acts properly discontinuously and cocompactly on $M$.
    Thus, $(M, \Gamma_4)$ is a pair described in Theorem~\ref{thm: g2} for nearly parallel $\operatorname{G}_2'$-manifold $\mathbf{H}^{4, 3}$ with automorphism group $p'(\operatorname{Spin}_0(4, 3)) \cong \operatorname{PO}_0(4, 3)$ (see Lemma~\ref{S34}). 
    Theorem~\ref{thm: g2} yields a contradiction.
\end{proof}

Following the same idea, we prove Proposition~\ref{prop:g2}. 
       
  \begin{proof}[Proof of Proposition~\ref{prop:g2}]
    Suppose that $\Gamma$ is $\mathbf{H}^{3, 3}$-convex cocompact in $\PO(3, 4)$.
    By \cite[Coro.~11.10]{DancigerGueritaudKassel2024realprojective} (see Remark~\ref{dgk}), the virtual cohomological dimension of $\Gamma$ is at most $3$ and the equality holds if and only if the Gromov boundary of $\Gamma$ is a topological $2$-sphere. 
    Assume that $\operatorname{vcd}(\Gamma) = 3$ hence $\partial_\infty \Gamma$ is a topological sphere. 
    
    Applying Theorem~\ref{thm:SST}, there exists a complete spacelike $3$-manifold $M$ in $\mathbf{H}^{3, 3}$ such that $\Gamma$ acts properly discontinuously and cocompactly on $M$. 
    Taking a lift $M_+$ of $M$ to $\mathbf{H}^{3, 3}_+$ and a finite index subgroup $\Gamma_+$ if necessary, we obtain a cocompact action of $\Gamma_+$ on $M_+$.
    We may moreover assume that the action of $\Gamma_+$ on $M_+$ is orientation-preserving.

    In \cite[Sec.~3]{CT} there is a $2$-form $\omega$ on $\mathbf{H}^{3, 3}_+$ defined from the almost paracomplex structure and it satisfies $\dd \omega = \varphi_0|_{\mathbf{H}^{3, 3}_+}$ where $\varphi_0$ is the standard negative $3$-form. 
    Moreover, both $\varphi_0$ and $\omega$ are $\operatorname{G}_2'$-invariant, so they descend to the compact quotient $N\coloneqq \Gamma_+ \backslash M_+$. 
    Without loss of generality, we assume that $\Gamma_+$ is torsion-free by Selberg's lemma, then the action is free and $N$ is a closed manifold. 
    
    By Lemma~\ref{positive}, $\varphi_0$ does not vanish on any spacelike $3$-subspace of $\mathbb{R}^{3, 4}$ (we have reversed the sign of the bilinear form), and hence it defines a volume form on $N$. However, by Stokes' theorem,
    \[\int_{N} \varphi_0 = \int_{N} \dd \omega = 0 \ ,\]
    a contradiction.      
  \end{proof}

\printbibliography

\end{document}